\documentclass[11pt,a4paper,leqno]{amsart}
\usepackage[T1]{fontenc}
\usepackage{amsmath,amssymb,esint,palatino,booktabs,pict2e}
\usepackage{xcolor}
\definecolor{linkblue}{RGB}{23,62,115}
\usepackage[colorlinks=true,allcolors=linkblue]{hyperref}

\numberwithin{equation}{section}
\newcommand{\R}{\mathbb{R}}
\newcommand{\C}{\mathbb{C}}
\newcommand{\ud}{\,\mathrm{d}}
\newcommand{\pair}[2]{\langle #1,#2\rangle}
\newcommand{\ave}[1]{\langle #1\rangle}
\newcommand{\lspan}{\operatorname{span}}
\newcommand{\BMO}{\operatorname{BMO}}
\newcommand{\supp}{\operatorname{supp}}
\newcommand{\loc}{\mathrm{loc}}
\newcommand{\eps}{\varepsilon}
\swapnumbers
\theoremstyle{plain}
\newtheorem{thm}[equation]{Theorem}
\newtheorem{lem}[equation]{Lemma}
\newtheorem{prop}[equation]{Proposition}
\newtheorem{cor}[equation]{Corollary}
\theoremstyle{definition}
\newtheorem{exmp}[equation]{Example}
\theoremstyle{remark}
\newtheorem{rem}[equation]{Remark}
\newcommand{\one}{\mathbf 1}
\newcommand{\bb}{\vec b}
\newcommand{\cN}{\mathcal N}
\newcommand{\V}{\mathcal V}
\newcommand{\Tt}{\mathfrak T}
\newcommand{\PP}{\mathcal P}
\newcommand{\A}{\mathcal A}
\newcommand{\Sp}{\mathcal S}

\newcommand{\J}{\mathcal J}
\newcommand{\K}{\mathbf K}
\newcommand{\RC}{\mathbf C}
\newcommand{\cM}{\mathcal M}
\newcommand{\del}{\Delta}
\newcommand{\av}[1]{\frac{1}{|#1|}\int_{#1}}
\newcommand{\avtwo}[1]{\frac{1}{|#1|^2}\iint_{#1\times #1}}
\newcommand{\avg}[2]{\ave{#1}_{#2}}
\newcommand{\HS}{\mathrm{HS}}
\newcommand{\euc}{L^2(\R^d;\C^d)}
\newcommand{\cT}{C_{\bb}}

\newcommand{\secref}[1]{Section~\ref{#1}}

\title{Two-sided sparse testing estimates for mixed commutators of Riesz transforms}
\author{Yuhao Wu}
\address{Center for Applied Mathematics, Tianjin University, Weijin Road 92, 300072 Tianjin, China}
\email{yuhao\_wu@tju.edu.cn}
\makeatletter
\@namedef{subjclassname@2020}{%
  \textup{2020} Mathematics Subject Classification}
\makeatother

\date{}
\begin{document}
\allowdisplaybreaks

\begin{abstract}
We establish two-sided estimates for mixed commutators of
Riesz transforms on $L^p(\mathbb R^d)$, $1<p<\infty$,
in terms of a common family of positive sparse tests
that differ only in the local integrability exponent
of the output.

For two symbols and $p=2$, our estimates strictly improve
both the necessary and the sufficient joint oscillation
conditions of Hyt\"onen, Li and Oikari.
In particular, we give a negative answer to their
conjecture on the necessity of Orlicz bump conditions.
Two Cantor-type constructions show that neither of the
new conditions characterizes boundedness, even for smooth
symbols with disjoint supports.

A key ingredient is a testing characterization of the
norm of positive dyadic operators whose kernel factors
admit a finite-dimensional representation before taking
absolute values.
\end{abstract}
\maketitle

\section{Introduction and main results}\label{sec:intro}
The characterization of boundedness of commutators in terms of
the oscillation of their symbols is a classical problem in harmonic
analysis. In their foundational work, Coifman, Rochberg and Weiss
\cite{CRW} established that the boundedness of the commutators
$[b,R_j]$ with the Riesz transforms on $L^p(\R^d)$, $1<p<\infty$,
is equivalent to $b\in\BMO$. For iterated commutators involving
distinct symbols, the situation is considerably more subtle.
Indeed, the kernel of $[b_1,[b_2,T]]$ involves the product
\[
 (b_1(x)-b_1(y))(b_2(x)-b_2(y)),
\]
which allows the oscillation of one symbol to compensate for that
of the other. Such compensation may yield boundedness even when
neither symbol belongs to $\BMO$. This phenomenon motivates the
study of joint oscillation conditions that capture the interaction
between the symbols.

The boundedness of iterated commutators has been extensively
studied in both weighted and unweighted settings. P\'erez and
Trujillo-Gonz\'alez \cite{PT} obtained weighted estimates for
commutators with several $\BMO$ symbols. In the two-weight setting,
Bloom's theorem for the Hilbert transform \cite{Bloom} and its
extension to Riesz transforms by Holmes, Lacey and Wick \cite{HLW}
relate oscillation to the two weights. Higher iterates and their
dependence on the symbol were studied in
\cite{HW,Hhigher,LOR2}. Sparse domination \cite{Lerner} led to
pointwise and weighted estimates for commutators \cite{LOR}
and to Bloom bounds for the associated sparse forms \cite{LLO}.
For distinct symbols, a different issue arises even with Lebesgue
measure on both sides: imposing separate conditions on the symbols
can lose the compensation between them.

Fix $1<p<\infty$, put $p'=p/(p-1)$ and let $\bb=(b_1,b_2)$. Write
\begin{equation}\label{eq:original}
 \cT T=[b_1,[b_2,T]],\qquad
 \cN_p(\bb)=\max_{1\le j\le d}\|\cT R_j\|_{L^p(\R^d)\to L^p(\R^d)} .
\end{equation}
Replacing the maximum by a sum changes the estimates by at most a dimensional factor. For two symbols we assume
\begin{equation}\label{eq:hyp}
 b_1,\ b_2,\ b_1b_2\in L^{\max(p,p')}_{\loc}(\R^d).
\end{equation}
The symbols may be complex. This assumption makes the form in \secref{sec:spaces} and all our tests well defined locally. The off-diagonal kernel of $\cT T$ is $K_T(x,y)\del(x,y)$, where
\begin{equation}\label{eq:delta}
 \del(x,y)=(b_1(x)-b_1(y))(b_2(x)-b_2(y)).
\end{equation}
The symmetry of $\del$ and oddness of the Riesz kernels give $\cN_p=\cN_{p'}$ by transposition. We write $\cN=\cN_2$ when discussing the original $L^2$ problem.

Hyt\"onen, Li and Oikari \cite{HLO} formulated this compensation
in terms of two joint oscillations. For an axis-parallel cube $Q$ let
$b_Q=\avg bQ=|Q|^{-1}\int_Q b$ and
$\|f\|_{p,Q}=\avg{|f|^p}Q^{1/p}$. Their quantities are
\[
 S_p=\sup_Q\|b_1-b_{1,Q}\|_{p,Q}\|b_2-b_{2,Q}\|_{p,Q},
\qquad
 T_p=\sup_Q\|(b_1-b_{1,Q})(b_2-b_{2,Q})\|_{p,Q}.
\]
The first quantity measures the oscillations separately on a
common cube. The second measures where the centered symbols are
large together. Under the local integrability hypotheses of
\cite[Theorems~2.4 and~3.10]{HLO}, $S_2+T_2$ is necessary for
$L^2$ boundedness, while $S_{2+\eps}+T_{2+\eps}$ is sufficient for
every $\eps>0$. More generally, replacing the three local norms by
Luxemburg norms gives $S_{A,B}$ and $T_C$ as in \secref{sec:spikes}.
We call a triple admissible if the Young functions
$\bar A,\bar B,\bar C$ belong to $B_2$, the integrability class
associated with the Orlicz maximal estimate of P\'erez \cite{Perez}.
In this notation the bounds of \cite{HLO} are
\begin{equation}\label{eq:HLO}
 S_2+T_2\lesssim_d \cN\lesssim_{d,A,B,C} S_{A,B}+T_C .
\end{equation}
The example in \cite[Section~4]{HLO} shows that
$S_2+T_2$ alone does not imply boundedness.
The necessity of the Orlicz condition was posed in
\cite[Conjecture~4.11]{HLO}.
We give a negative answer to this conjecture in
Theorem~\ref{thm:spikes}.
While preparing this manuscript, we became aware
that Takesako \cite[Theorem~1.3]{Takesako} had
independently obtained a negative answer to the
same conjecture.

We seek a common refinement of the two bounds in \eqref{eq:HLO}.
Our tests measure the action of the joint kernel factor across
a sparse family of cubes. For $1<p<\infty$, we use the same
testing functions and the same exterior norms in both estimates.
Only the exponent of the output on a fixed dilate of the testing
cube changes. At $p=2$ this gives a strictly stronger necessary
condition and a strictly weaker sufficient condition, even when
the Orlicz bumps may depend on the symbols.

The choice of tests is suggested by two-weight theory. For
nonnegative symbols with disjoint supports, one of the two
off-diagonal terms on $L^2$ is $b_1R_j(b_2 f)$. Substituting
$f=b_2 h$ gives
\[
 \|b_1 R_j(b_2 f)\|_2=\|R_j(b_2^2 h)\|_{L^2(b_1^2)},
 \qquad \|f\|_2=\|h\|_{L^2(b_2^2)}.
\]
Testing on cubes plays a central role for positive operators
\cite{Sawyer,HHL} and in the two-weight theory of the Hilbert
transform \cite{LSU,LSSU,LaceyII,HHT,Lacey}. For general symbols,
$|\del(x,y)|$ need not factor into a weight in each variable.
There is, however, a finite-dimensional structure before taking
the absolute value. In the spirit of the kernel formulation of
generalized commutators in \cite{HConv}, write
\begin{equation}\label{eq:expand}
 \del(x,y)=(b_1b_2)(x)+(b_1b_2)(y)-b_1(x)b_2(y)-b_2(x)b_1(y).
\end{equation}
Thus $\one_Q\del(x,\cdot)$ belongs to
\[
 \V_Q=\one_Q\lspan_{\C}\{1,b_1,b_2,b_1b_2\},\qquad r_Q=\dim\V_Q\le4 .
\]
Both $\del$ and $\V_Q$ are invariant under adding constants to the symbols. We use this space twice, first to retain the signs in the kernel and then to form a positive majorant.

Let $q$ denote either $p$ or $p'$, with conjugate exponent $q'$. Norms without a cube subscript use unnormalized Lebesgue measure. For a unit vector $v\in L^{q'}$, the function
\[
 J_{q'}v=|v|^{q'-2}\bar v\quad\text{on }\{v\ne0\},\qquad J_{q'}v=0\quad\text{elsewhere}
\]
has $L^q$ norm one and $\int vJ_{q'}v=1$. This choice matches the bilinear kernel pairing even for complex symbols. Fix a radial $\chi\in C_c^\infty$ with $0\le\chi\le1$, equal to one on the unit ball and zero outside the ball of radius two. Set $\K(z)=c_d z/|z|^{d+1}$ and
\begin{equation}\label{eq:signed}
 \begin{split}
 \RC_\delta f(x)&=\int_{\R^d}(1-\chi((x-y)/\delta))\K(x-y)\del(x,y)f(y)\ud y,\\
 \Tt_q&=\sup_{Q,\,\delta>0}\ \sup_{\substack{v\in\V_Q\\\|v\|_{q'}=1}}
 \|\RC_\delta(J_{q'}v)\|_{L^q(\R^d;\C^d)} .
 \end{split}
\end{equation}
Here $f$ is compactly supported in $L^q$. When $q\ne2$ the inputs $J_{q'}v$ need not form a linear space. Constants may depend on the fixed cutoff. The exterior part of this test has a simple expression
\begin{equation}\label{eq:E}
 E_q[D]=\sup_Q\left(\int_{(3Q)^c}
 \left(\int_Q\frac{|D(x,y)|^{q'}}{|x-y|^{dq'}}\ud y\right)^{q/q'}\ud x\right)^{1/q},
 \qquad E_q=E_q[\del].
\end{equation}
The order of integration matters. The inner norm is in the input variable.

For the positive tests, take the pointwise supremum of the
moduli of these same inputs,
\begin{equation}\label{eq:w}
 w_{Q,q}=\sup_{\substack{v\in\V_Q\\\|v\|_{q'}=1}} |v|^{q'-1}.
\end{equation}
This single function has uniformly bounded $L^q$ norm by Lemma~\ref{lem:envelope}. A family $\Sp$ is $\eta$-sparse if there are pairwise disjoint measurable $D_P\subset P$ with $|D_P|\ge\eta |P|$. Define
\begin{equation}\label{eq:P}
 \A_{\Sp}^{\del}h(x)=\sum_{P\in\Sp}\one_P(x)\av P|\del(x,y)|h(y)\ud y,\qquad
 \PP_{q,q}=\sup_{Q,\Sp}\|\A_{\Sp}^{\del}w_{Q,q}\|_q .
\end{equation}
Here and below the supremum uses arbitrary cubes $Q$ and finite $1/2$-sparse families. The cube $Q$ need not belong to $\Sp$.

To see the role of the local output, keep the exterior exponent fixed and allow $1\le s\le q$ on $3Q$. Put
\begin{equation}\label{eq:pbridge}
 \begin{split}
 \|h\|_{q,s;Q}&=\left(|3Q|\|h\|_{s,3Q}^{q}+\|\one_{(3Q)^c}h\|_q^q\right)^{1/q},\\
 \PP_{q,s}&=\sup_{Q,\Sp}\|\A_\Sp^\del w_{Q,q}\|_{q,s;Q}.
 \end{split}
\end{equation}
The volume factor ensures that $s=q$ recovers \eqref{eq:P} exactly.

\begin{thm}[Two-sided estimates]\label{thm:main}
Assume \eqref{eq:hyp}. For $q\in\{p,p'\}$ and $1\le s<q$,
\begin{equation}\label{eq:main}
 \PP_{q,s}\simeq_{d,q,s} E_q
 \lesssim_{d,q}\Tt_q\lesssim_{d,q}\cN_p
 \lesssim_{d,p}\PP_{p,p}+\PP_{p',p'} .
\end{equation}
The same upper bound holds for $\|\cT T\|_{p\to p}$ when $T$ is an $L^2$-bounded Calder\'on--Zygmund operator with Dini continuous kernel, with an additional dependence on $T$.

At $p=2$ write $\Tt=\Tt_2$, $\PP_s=\PP_{2,s}$ and $w_Q=w_{Q,2}$. For $0<\eps\le1$ and every admissible triple,
\begin{equation}\label{eq:chain}
 S_2+T_2\lesssim_d \PP_{2-\eps}\simeq_{d,\eps} E_2
 \lesssim_d\Tt\lesssim_d\cN\lesssim_d\PP_2
 \lesssim_{d,A,B,C} S_{A,B}+T_C .
\end{equation}
\end{thm}

In particular, for $0<\eps\le\min(p,p')-1$ the same family of positive tests occurs on both sides,
\[
 \PP_{p,p-\eps}+\PP_{p',p'-\eps}
 \lesssim_{d,p,\eps}\cN_p\lesssim_{d,p}\PP_{p,p}+\PP_{p',p'} .
\]
By \eqref{eq:main}, the testing quantity on the left-hand
side is equivalent to $E_p+E_{p'}$. In particular, the
necessary condition is independent of the choice of
$\eps$ in the above range.

\medskip
\noindent\textbf{Mixed commutators of arbitrary order.}
For $m$ symbols the kernel factor is
$\prod_{i=1}^m(b_i(x)-b_i(y))$. Its slices lie locally in the span
of the $2^m$ subset products of the symbols, including the empty
product. With the tests formed from this span,
Corollary~\ref{cor:higher} gives, under the local integrability
assumptions of \secref{sec:higher},
\[
 \PP_{p,p-\eps}+\PP_{p',p'-\eps}
 \lesssim_{d,m,p,\eps}\cN_p^{(m)}
 \lesssim_{d,m,p}\PP_{p,p}+\PP_{p',p'} ,
\]
where $\cN_p^{(m)}$ denotes the maximum of the $L^p$ norms of
the $m$-fold Riesz commutators and $\eps$ has the same range as above.

\medskip
\noindent\textbf{Strict improvements for two symbols on $L^2$.}
For every $0<\eps\le1$, the following inclusions are strict
among pairs satisfying \eqref{eq:hyp} with $p=2$.
\begin{equation}\label{eq:classchain}
\begin{aligned}
 \bigcup_{\bar A,\bar B,\bar C\in B_2}\{S_{A,B}+T_C<\infty\}
 &\subsetneq \{\PP_2<\infty\}\subsetneq\{\cN<\infty\}\\
 &\subsetneq\{\PP_{2-\eps}<\infty\}\subsetneq\{S_2+T_2<\infty\}.
\end{aligned}
\end{equation}
The outer inclusions quantify the improvements over \eqref{eq:HLO}.
On the necessary side, Example~\ref{ex:growth} exhibits a pair
with finite $S_2+T_2$ whose exterior norm $E_2$ diverges.
On the sufficient side, the union in \eqref{eq:classchain}
allows the three Young functions to depend on the pair.
The key point is to verify the full positive test for a pair
outside this entire union.

\begin{thm}[Strict improvement of the Orlicz sufficient condition]\label{thm:spikes}
For every $d\ge1$ there are nonnegative, locally bounded symbols
with disjoint supports such that
\[
 \PP_2<\infty,\qquad
 S_{A,B}=\infty\quad\text{whenever }\bar A,\bar B\in B_2 .
\]
Moreover, each $\cT R_j$ is Hilbert--Schmidt and
$\sup_Q\|(b_1-b_{1,Q})(b_2-b_{2,Q})\|_{\infty,Q}<\infty$.
\end{thm}

In particular, $T_C$ is finite for every Young
function $C$. Thus the failure of the Orlicz
condition occurs entirely in the separate
oscillations, even under the stronger assumption
$\PP_2<\infty$.

\medskip
\noindent\textbf{Limits of the positive tests.}
The two middle inclusions in \eqref{eq:classchain} concern
the gap between the tests and boundedness itself.
\begin{thm}[Two Cantor examples]\label{thm:tree}
For each $d\ge1$ there exist nonnegative $A_0,A_{1/8},B\in C^\infty(\R^d)\cap L^2(\R^d)$ with $A_0B=A_{1/8}B=0$ such that
\begin{align}
 \PP_{2-\eps}(A_{1/8},B)&<\infty \quad(0<\eps\le1),
 &\cN(A_{1/8},B)&=\infty,\label{eq:lowfailure}\\
 \cN(A_0,B)&<\infty,
 &\PP_2(A_0,B)&=\infty.\label{eq:highfailure}
\end{align}
In \eqref{eq:lowfailure} the commutator with $R_1$ is unbounded.
\end{thm}

The two pairs differ only in the position of a bump between the two children of each Cantor cube. At the center, the leading terms from the two children have opposite signs and equal magnitudes. Shifting the bump creates an average that accumulates over the generations. The full positive test counts the contributions from both children even in the centered configuration.

The preceding examples leave open the possibility
of a characterization that retains the cancellation
of the original kernel. In particular, it is natural
to ask whether the signed testing condition
$\Tt_2<\infty$ is sufficient for the $L^2$ boundedness
of the Riesz commutators. More quantitatively, does
the estimate
\[
 \cN\lesssim_d\Tt_2
\]
hold?

\medskip
\noindent\textbf{The dyadic testing theorem.}
The upper bound has an exact operator interpretation. For each
finite family $\Sp$ in a single dyadic grid, even without a
sparseness assumption, Proposition~\ref{prop:dyad} gives
\[
 \|\A_\Sp^\del\|_{p\to p}
 \simeq_p \sup_Q\|\A_\Sp^\del w_{Q,p}\|_p
       +\sup_Q\|\A_\Sp^\del w_{Q,p'}\|_{p'}.
\]
The constants are independent of the depth of the family.
This testing theorem applies more generally to $|D(x,y)|$ with symmetric modulus and
$D(x,y)=a(x)^{\mathrm t}c(y)$ as in \eqref{eq:factor}. It is
important here that finite rank is assumed before taking the
modulus. The positive kernel itself need not have finite rank.
Convex body domination \cite{NPTV} then transfers the upper bound
to the commutator.

\medskip
\noindent\textbf{Organization of the paper.}
Section~\ref{sec:spaces} constructs the testing envelope and
recovers local oscillation from the exterior norm.
Section~\ref{sec:necessary} proves necessity and identifies all
lowered tests with the exterior norm. Section~\ref{sec:positive}
proves the dyadic testing theorem and the upper estimate.
Section~\ref{sec:spikes} compares the full test with the Orlicz
conditions and proves Theorem~\ref{thm:spikes}.
Section~\ref{sec:model} proves Theorem~\ref{thm:tree}.
Section~\ref{sec:higher} extends both estimates to arbitrary order.

% -------------------------------------------------------------------
\section{Preliminaries}\label{sec:spaces}
We use Lebesgue measure unless a different measure is indicated. For references with linked preprints, theorem numbers refer to those versions. Cubes have finite positive side length, and their dilates are concentric. We use half-open representatives when partitions are involved. The inner product is linear in the first argument. Our normalization of $R_j$ has multiplier $-i\xi_j/|\xi|$, so $K_1(z)=1/(\pi z)$ when $d=1$.

\subsection{Forms and test functions}
For $f,g\in L^\infty_c$ (bounded, compactly supported functions) and $T$ bounded on $L^2$, define
\begin{equation}\label{eq:form}
\begin{aligned}
 \pair{\cT T f}g
 &=\pair{Tf}{\overline{b_1b_2}g}
   -\pair{T(b_2 f)}{\overline{b_1}g}
   -\pair{T(b_1 f)}{\overline{b_2}g}
   +\pair{T(b_1b_2 f)}g .
\end{aligned}
\end{equation}
Each pairing is well defined by \eqref{eq:hyp}. We allow the least bound relative to $\|f\|_p\|g\|_{p'}$ to be infinite. On separated supports the kernel is $\del(x,y)K_T(x,y)$. For the bilinear pairing $\int f g$, transposition of \eqref{eq:form} with $T=R_j$ changes its sign since $R_j^{\mathrm t}=-R_j$. This proves the norm identity used in the introduction, including the case of infinite norms.

We shall use the following elementary fact several times. From a compact spanning set in a complex space of dimension $r>0$, choose $r$ vectors maximizing the absolute determinant in fixed coordinates. Every member of the set is a linear combination of these vectors with each coefficient of modulus at most one. Replacing a column in the determinant proves this assertion. We use the empty selection for the zero space, with maximum zero.

\begin{lem}\label{lem:envelope}
The envelope in \eqref{eq:w} is well defined up to null sets. For $v\in\V_Q$,
\begin{equation}\label{eq:envelope}
 \|w_{Q,q}\|_q\le r_Q^{q'-1},\qquad
 |v|^{q'-1}\le\|v\|_{q'}^{q'-1}w_{Q,q},\qquad
 \|v\|_{q'}\le\int_Q|v|w_{Q,q}.
\end{equation}
\end{lem}
\begin{proof}
Fix measurable representatives of a basis of $\V_Q$ and represent
every element of $\V_Q$ by the corresponding linear combination.
Outside a common null set, point evaluation is continuous in the
coefficients. Thus the supremum in \eqref{eq:w} may be taken over
a countable dense subset of the unit sphere of $\V_Q$ in $L^{q'}$.
In particular, $w_{Q,q}$ is measurable and independent of the
choice of representatives up to null sets.

By the determinant argument above, we may choose a basis
$e_1,\ldots,e_{r_Q}$ from this unit sphere such that every
$v\in\V_Q$ with $\|v\|_{q'}=1$ admits a representation
\[
 v=\sum_{i=1}^{r_Q}a_i e_i,
 \qquad |a_i|\le 1.
\]
Consequently,
\[
 w_{Q,q}^{1/(q'-1)}
 =\sup_{\substack{v\in\V_Q\\ \|v\|_{q'}=1}}|v|
 \le \sum_{i=1}^{r_Q}|e_i|.
\]
Since $q'/(q'-1)=q$, the triangle inequality gives
\[
 \|w_{Q,q}\|_q^{1/(q'-1)}
 =\big\|w_{Q,q}^{1/(q'-1)}\big\|_{q'}
 \le \sum_{i=1}^{r_Q}\|e_i\|_{q'}
 =r_Q,
\]
which proves the first estimate in \eqref{eq:envelope}.

For any nonzero $v\in\V_Q$, applying the definition of $w_{Q,q}$
to $v/\|v\|_{q'}$ gives
\[
 |v|^{q'-1}\le \|v\|_{q'}^{q'-1}w_{Q,q}.
\]
Multiplying by $|v|$ and integrating over $Q$, we obtain
\[
 \|v\|_{q'}^{q'}
 \le \|v\|_{q'}^{q'-1}\int_Q |v|w_{Q,q}.
\]
Dividing by $\|v\|_{q'}^{q'-1}$ proves the last estimate.
The case $v=0$ is immediate.
\end{proof}

\subsection{From exterior norms to local oscillation}
For measurable $D$ write
\[
 M_{q,q'}(D)=\sup_Q |Q|^{-1}\|\one_{Q^2}D\|_{L^q_x(L^{q'}_y)},\qquad
 M_t(D)=\sup_Q\left(\avtwo Q|D(x,y)|^t\ud y\ud x\right)^{1/t}.
\]
The two normalizations agree at $q=t=2$. See also \cite[Section~7]{HConv} for the kernel formulation of local oscillation.

\begin{lem}\label{lem:moment}
For every measurable $D$ and $1<q<\infty$,
\begin{equation}\label{eq:tailtolocal}
 M_{q,q'}(D)\lesssim_{d,q} E_q[D].
\end{equation}
For two symbols, $M_2(\del)\simeq S_2+T_2$.
\end{lem}
\begin{proof}
Fix a cube $Q$ of side length $L$. For $t=2^{-k}L$, $k\ge0$,
consider the shell
\[
 \Gamma_t=\{(x,y)\in Q^2:t/2<|x-y|_\infty\le t\}.
\]
Partition $Q$ into a family $\mathcal P_t$ of subcubes $P$ of
side length $t/8$. If $(x,y)\in\Gamma_t$ and $y\in P$, then
\[
 \frac{7t}{16}<|x-c_P|_\infty\le\frac{17t}{16},
\]
where $c_P$ denotes the center of $P$. Thus
$x\in17P\setminus3P$ up to boundaries, and $|x-y|\le\sqrt d\,t$.
Setting
\[
 F_P(x)=\left(\int_P\one_{\Gamma_t}(x,y)
 |D(x,y)|^{q'}\ud y\right)^{1/q'},
\]
we obtain
\[
 F_P(x)\lesssim_d t^d\one_{17P\setminus3P}(x)
 \left(\int_P\frac{|D(x,y)|^{q'}}{|x-y|^{dq'}}
 \ud y\right)^{1/q'}.
\]
In particular, $\|F_P\|_q\lesssim_d t^d E_q[D]$.

Since the cubes $17P$ have bounded overlap, at each $x$ only
a bounded number of the functions $F_P$ are nonzero. Hence,
using the disjointness of the input cubes, we have
\begin{align*}
 \|\one_{\Gamma_t}D\|_{L^q_x(L^{q'}_y)}^q
 &=\int_Q\left(\sum_{P\in\mathcal P_t}
 F_P(x)^{q'}\right)^{q/q'}\ud x\\
 &\lesssim_{d,q}\sum_{P\in\mathcal P_t}\|F_P\|_q^q\\
 &\lesssim_{d,q}(L/t)^d t^{dq}E_q[D]^q.
\end{align*}
Taking $q$th roots gives
\[
 \|\one_{\Gamma_t}D\|_{L^q_x(L^{q'}_y)}
 \lesssim_{d,q}(L/t)^{d/q}t^d E_q[D]
 =2^{-kd/q'}|Q|E_q[D].
\]
Since the shells cover $Q^2$ up to the diagonal, summing in
$k$ by the triangle inequality yields
\[
 \|\one_{Q^2}D\|_{L^q_x(L^{q'}_y)}
 \lesssim_{d,q}|Q|E_q[D]
 \sum_{k=0}^\infty 2^{-kd/q'}
 \lesssim_{d,q}|Q|E_q[D].
\]
Dividing by $|Q|$ and taking the supremum over $Q$ proves
\eqref{eq:tailtolocal}.

For the second assertion, fix a cube $Q$ and write
$u=b_1-b_{1,Q}$ and $v=b_2-b_{2,Q}$. Decompose
$\del(x,y)=F(x,y)-G(x,y)$, where
\[
 F(x,y)=u(x)v(x)+u(y)v(y),\qquad
 G(x,y)=u(x)v(y)+u(y)v(x).
\]
Since $\avg uQ=\avg vQ=0$, the functions $F$ and $G$ are
orthogonal with respect to normalized measure on $Q^2$.
Indeed, each term in the expansion of $F\overline G$ integrates
to zero in at least one variable. Moreover, the cross terms in
the expansions of $|F|^2$ and $|G|^2$ contribute
$2|\avg{uv}Q|^2$ and $2|\avg{u\bar v}Q|^2$, respectively.
Consequently,
\begin{align}
 \avtwo Q|\del(x,y)|^2\ud y\ud x
 &=2\|uv\|_{2,Q}^2+2\|u\|_{2,Q}^2\|v\|_{2,Q}^2
 \notag\\*
 &\quad+2|\avg{uv}Q|^2+2|\avg{u\bar v}Q|^2.
 \label{eq:ortho}
\end{align}
By Cauchy--Schwarz, the last two terms are each bounded by
$2\|u\|_{2,Q}^2\|v\|_{2,Q}^2$. Therefore,
\[
 \left(\avtwo Q|\del(x,y)|^2\ud y\ud x\right)^{1/2}
 \simeq \|uv\|_{2,Q}+\|u\|_{2,Q}\|v\|_{2,Q}.
\]
Taking the supremum over $Q$ completes the proof.
\end{proof}

\begin{lem}\label{lem:count}
For every finite $\eta$-sparse family and $x\ne y$,
\begin{equation}\label{eq:count}
 \sum_{\substack{P\in\Sp\\x,y\in P}}|P|^{-1}
 \lesssim_d \eta^{-1}|x-y|^{-d}.
\end{equation}
\end{lem}
\begin{proof}
Indeed the side lengths start at $|x-y|_\infty$. At each dyadic scale all contributing cubes lie in a fixed dilate of a cube about $x$ of that scale, so disjointness of the major subsets bounds their number by $C_d/\eta$. Sum the resulting geometric series.
\end{proof}

% -------------------------------------------------------------------
\section{Necessity and the local output exponent}\label{sec:necessary}

\subsection{Passing to smooth truncations}
\begin{lem}\label{lem:mod}
If $U=\cT R_j$ is bounded on $L^q$, then
$\|(\RC_\delta)_j\|_{q\to q}\le (1+\|\widehat\chi\|_1)\|U\|_{q\to q}$ uniformly in $\delta>0$.
\end{lem}
\begin{proof}
Write $M_\xi f(x)=e^{2\pi i x\cdot\xi}f(x)$ and consider the
weak operator integral
\begin{equation}\label{eq:mod}
 U-\int_{\R^d}\widehat\chi(\xi)
 M_{\xi/\delta}U M_{-\xi/\delta}\ud\xi .
\end{equation}
Since modulations are isometries on $L^q$, the operator in
\eqref{eq:mod} has norm at most
\[
 \|U\|_{q\to q}
 +\int_{\R^d}|\widehat\chi(\xi)|
 \|M_{\xi/\delta}U M_{-\xi/\delta}\|_{q\to q}\ud\xi
 =(1+\|\widehat\chi\|_1)\|U\|_{q\to q}.
\]
It remains to identify this operator with $(\RC_\delta)_j$.

We first consider the scalar Riesz transform $R_j$. Conjugation
by modulations multiplies its distributional kernel by
$e^{2\pi i(x-y)\cdot\xi/\delta}$. By Fourier inversion,
\[
 1-\int_{\R^d}\widehat\chi(\xi)
 e^{2\pi i(x-y)\cdot\xi/\delta}\ud\xi
 =1-\chi((x-y)/\delta).
\]

Consequently, the operator
$
 R_j-\int_{\R^d}\widehat\chi(\xi)
 M_{\xi/\delta}R_jM_{-\xi/\delta}\ud\xi
$
has kernel $(1-\chi((x-y)/\delta))K_j(x-y)$.
This identity holds first on smooth compactly supported test
functions by the rapid decay of $\widehat\chi$, and then on
compactly supported $L^2$ test functions by density, since the
truncated kernel is bounded on bounded rectangles.

Applying this identity to the four pairings in \eqref{eq:form}
and using the fact that multiplication by the symbols commutes
with modulations, we obtain, for $f,g\in L^\infty_c$,
\begin{align*}
 &\langle Uf,g\rangle
 -\int_{\R^d}\widehat\chi(\xi)
 \langle M_{\xi/\delta}UM_{-\xi/\delta}f,g\rangle\ud\xi\\
 &\quad=
 \iint_{\R^d\times\R^d}
 (1-\chi((x-y)/\delta))K_j(x-y)
 \del(x,y)f(y)\overline{g(x)}\ud y\ud x\\
 &\quad=\langle(\RC_\delta)_jf,g\rangle.
\end{align*}
Finally, by \eqref{eq:hyp} and \eqref{eq:expand}, the truncated
kernel times $\del$ belongs to $L^q_x(L^{q'}_y)$ on bounded
rectangles. Approximation in $L^q$ on the input support and
exhaustion of the output region therefore extend the identity
to all compactly supported $L^q$ inputs. The asserted bound
now follows from \eqref{eq:mod}.
\end{proof}

Since $\|J_{q'}v\|_q=1$ for every test in \eqref{eq:signed}, Lemma~\ref{lem:mod} and transposition give $\Tt_q\lesssim_d\cN_p$.

\subsection{Recovering the exterior norm}
The best input for a given output point can depend on that point. The following argument replaces these varying inputs by a fixed finite list on each cube.

\begin{lem}\label{lem:exterior}
Let $\Tt_q^{\rm loc}$ be the test in \eqref{eq:signed} restricted to outputs in $3Q$. Then
\begin{equation}\label{eq:exteriorequiv}
 \Tt_q\simeq_{d,q} E_q+\Tt_q^{\rm loc}.
\end{equation}
The exterior test alone is equivalent to $E_q$, even if restricted to $0<\delta<\ell(Q)/2$.
\end{lem}
\begin{proof}
By the kernel size estimate and H\"older's inequality,
\[
 |\RC_\delta(J_{q'}v)(x)|
 \lesssim_d
 \left(\int_Q\frac{|\del(x,y)|^{q'}}
 {|x-y|^{dq'}}\ud y\right)^{1/q'},
\]
since $\|J_{q'}v\|_q=1$. This gives the exterior upper
estimate uniformly in $\delta$.

Conversely, fix $Q$ with center $z_Q$ and take
$0<\delta<\ell(Q)/2$. For $x\notin3Q$, put
$\rho=|x-z_Q|_\infty$ and choose $j$ such that
$|x_j-z_{Q,j}|=\rho$. For $y\in Q$, we have
$|x_j-y_j|\ge 2\rho/3$ and $|x-y|\simeq_d\rho$.
Thus the cutoff disappears and $K_j(x-y)$ has constant sign,
with modulus between $c\rho^{-d}$ and $C\rho^{-d}$.

To make the choice of test functions independent of $x$,
choose an $\alpha$-net $\{v_i\}_{i=1}^N$ of the $L^{q'}$
unit sphere of $\V_Q$, where
$N\le(1+2/\alpha)^{2r_Q}$ by the disjoint ball volume bound.
For $h=\one_Q\del(x,\cdot)\ne0$, choose $i$ such that
$h/\|h\|_{q'}=v_i+e$ with $\|e\|_{q'}\le\alpha$.
Since $v_iJ_{q'}v_i=|v_i|^{q'}$, we obtain
\begin{align*}
 \frac{|(\RC_\delta J_{q'}v_i)_j(x)|}{\|h\|_{q'}}
 &\ge \left|\int_Q K_j(x-y)|v_i(y)|^{q'}\ud y\right|
 -C\rho^{-d}\|e\|_{q'}\|J_{q'}v_i\|_q\\
 &\ge(c-C\alpha)\rho^{-d}.
\end{align*}
Choosing $\alpha$ so that $C\alpha\le c/2$ gives
\[
 \left(\int_Q\frac{|\del(x,y)|^{q'}}
 {|x-y|^{dq'}}\ud y\right)^{1/q'}
 \lesssim_d\max_{1\le i\le N}|\RC_\delta J_{q'}v_i(x)|.
\]
Taking $L^q$ norms on $(3Q)^c$ costs at most a factor
$N^{1/q}$, which is uniformly bounded since $r_Q\le4$.
This proves the exterior equivalence. Splitting the output
into $3Q$ and its complement gives \eqref{eq:exteriorequiv}.
\end{proof}

\begin{rem}[The Hilbert space case]\label{rem:hilbert}
For $q=2$ we have $J_2v=\bar v$. With any orthonormal basis $(u_{Q,k})$ of $\V_Q$,
\[
 w_Q=\left(\sum_k|u_{Q,k}|^2\right)^{1/2},\qquad
 \|w_Q\|_2=\sqrt{r_Q},\qquad
 \Tt_2\simeq\sup_{Q,\delta}\left(\sum_k
 \|\RC_\delta\overline{u_{Q,k}}\|_{\euc}^2\right)^{1/2}.
\]
The first identity follows by taking the supremum over unit coefficient vectors. The last compares the operator and Hilbert--Schmidt norms on a space of dimension at most four, so the loss is at most two. Lemmas~\ref{lem:moment} and~\ref{lem:exterior} now give $S_2+T_2\lesssim_d E_2\lesssim_d\Tt_2$.
\end{rem}

\subsection{Lowering the local exponent}
\begin{prop}\label{prop:output}
For $1\le s<q$, $\PP_{q,s}\simeq_{d,q,s}E_q$.
\end{prop}
\begin{proof}
We first prove $E_q\lesssim_d\PP_{q,s}$. Fix $Q$ and consider
the $1/2$-sparse chain $\Sp_n=\{2^kQ:0\le k\le n\}$.
For $x\in2^nQ\setminus3Q$, let $P$ be the smallest cube in
$\Sp_n$ containing $x$. Then $|P|\simeq_d|x-y|^d$ for
$y\in Q$. Since $\one_Q\del(x,\cdot)\in\V_Q$, we obtain
from \eqref{eq:envelope} that
\begin{align*}
 \A_{\Sp_n}^{\del}w_{Q,q}(x)
 \ge\frac1{|P|}\int_Q|\del(x,y)|w_{Q,q}(y)\ud y
 \ge\frac1{|P|}\|\one_Q\del(x,\cdot)\|_{q'}
 \gtrsim_d
 \left(\int_Q\frac{|\del(x,y)|^{q'}}
 {|x-y|^{dq'}}\ud y\right)^{1/q'}.
\end{align*}
Taking $L^q$ norms on $2^nQ\setminus3Q$ and letting
$n\to\infty$ proves the desired estimate, even for $s=q$.

Conversely, fix $Q$ and $\Sp$, and put $w=w_{Q,q}$ and
$B=M_{q,q'}(\del)$. By \eqref{eq:count} and H\"older's
inequality,
\[
 \A_\Sp^\del w(x)
 \lesssim_d
 \int_Q\frac{|\del(x,y)|}{|x-y|^d}w(y)\ud y
 \le
 \left(\int_Q\frac{|\del(x,y)|^{q'}}
 {|x-y|^{dq'}}\ud y\right)^{1/q'}\|w\|_q.
\]
Hence
$\|\one_{(3Q)^c}\A_\Sp^\del w\|_q\lesssim_d E_q\|w\|_q$.

For the local estimate, split $\Sp$ into $\Sp_1$ and $\Sp_2$
according as $\ell(P)\le\ell(Q)$ or $\ell(P)>\ell(Q)$.
Take $g\ge0$ supported on $3Q$ with $\|g\|_{s'}=1$,
allowing $s'=\infty$. Every contributing cube in $\Sp_1$
is contained in $3Q$. Applying H\"older's inequality first
in $y$ and then in $x$ gives
\begin{align*}
 &\frac1{|P|}\int_P\int_P
 |\del(x,y)|w(y)g(x)\ud y\ud x\\
 &\quad\le
 \frac1{|P|}\|\one_{P^2}\del\|_{L^q_x(L^{q'}_y)}
 \|\one_Pw\|_q\|\one_Pg\|_{q'}\\
 &\quad\le B|P|\|w\|_{q,P}\|g\|_{q',P}.
\end{align*}
Thus, by sparseness and H\"older's inequality,
\begin{align*}
 \int_{3Q}\A_{\Sp_1}^\del w\,g
 &\le B\sum_{\substack{P\in\Sp_1\\P\subseteq3Q}}
 |P|\|w\|_{q,P}\|g\|_{q',P}\\
 &\le 2B\int_{3Q}\cM_qw\,\cM_{q'}g\\
 &\le 2B\|\cM_qw\|_{L^s(3Q)}\|\cM_{q'}g\|_{s'},
\end{align*}
where $\cM_t h=(M(|h|^t))^{1/t}$ and $M$ is the
Hardy--Littlewood maximal operator.

Since $s<q$ and $s'>q'$, the weak and strong type estimates
for $M$ yield
\begin{align*}
 \|\cM_qw\|_{L^s(3Q)}
 &\lesssim_{q,s}|3Q|^{1/s-1/q}
 \|\cM_qw\|_{L^{q,\infty}}
 \lesssim_{d,q,s}|3Q|^{1/s-1/q}\|w\|_q,\\
 \|\cM_{q'}g\|_{s'}
 &=\|M(|g|^{q'})\|_{s'/q'}^{1/q'}
 \lesssim_{d,q,s}\|g\|_{s'}=1.
\end{align*}
By duality,
\[
 |3Q|^{1/q}\|\A_{\Sp_1}^\del w\|_{s,3Q}
 \lesssim_{d,q,s}B\|w\|_q.
\]
This is the only step requiring $s<q$.

For $P\in\Sp_2$, restricting both variables to $3Q$ gives
\begin{align*}
 \left\|\one_{3Q}\one_P
 \frac1{|P|}\int_P|\del(\cdot,y)|w(y)\ud y
 \right\|_q
 \le\frac{\|\one_{(3Q)^2}\del\|_{L^q_x(L^{q'}_y)}}
 {|P|}\|w\|_q
 \le\frac{|3Q|}{|P|}B\|w\|_q.
\end{align*}
By sparseness, only $O_d(1)$ contributing cubes occur at
each dyadic scale, since they all meet $Q$ and their major
subsets are pairwise disjoint. Summing geometrically,
\[
 |3Q|^{1/q}\|\A_{\Sp_2}^\del w\|_{s,3Q}
 \le\|\one_{3Q}\A_{\Sp_2}^\del w\|_q
 \lesssim_d B\|w\|_q\sum_{k=0}^\infty2^{-kd}
 \lesssim_d B\|w\|_q.
\]
Combining these estimates with \eqref{eq:tailtolocal}
and \eqref{eq:envelope}, we conclude that
\[
 \|\A_\Sp^\del w_{Q,q}\|_{q,s;Q}
 \lesssim_{d,q,s}(E_q+B)\|w_{Q,q}\|_q
 \lesssim_{d,q,s}E_q.
\]
Taking the suprema completes the proof.
\end{proof}

\subsection{Growth at infinity}
The next example shows how a bounded local oscillation can coexist with an infinite square tail. It is the $d$-dimensional analogue of the growth example in \cite[Theorem~4.5]{HLO}.

\begin{exmp}\label{ex:growth}
Take $Q_0=[-1/2,1/2]^d$,
\[
 b_1=\one_{Q_0},\qquad b_2(x)=|x|^{d/2}\one_{\{|x|\ge4\sqrt d\}}.
\]
Only cubes meeting both supports contribute to $M_2(\del)$. Such a cube of side $L$ lies in $B(0,C_dL)$ and $L\gtrsim1$. Since $b_1b_2=0$,
\[
 \frac{\|\del\|_{L^2(Q^2)}^2}{|Q|^2}
 \le \frac{2|Q_0|}{L^{2d}}\int_{|y|\le C_dL}|y|^d\ud y\lesssim_d1.
\]
Hence $S_2+T_2<\infty$. In the tail from $Q_0$, each exterior dyadic annulus contributes a fixed amount, since the integral dominates a positive multiple of $\int_{4\sqrt d}^\infty t^{-1}\ud t$. Thus $E_2=\infty$.
\end{exmp}

% -------------------------------------------------------------------
\section{Sufficiency by positive sparse testing}\label{sec:positive}
We prove a testing theorem for the positive operators themselves. The main difficulty is that a sum of absolute values of elements of $\V_Q$ need not be the modulus of a single element of that space. We group the terms on each chain so that a maximum controls every partial sum while each term is counted only a bounded number of times. This is the content of Lemmas~\ref{lem:groups} and~\ref{lem:ancestors}. In Proposition~\ref{prop:dyad} we apply the resulting bounds to a pair of extremizers. The nesting of dyadic cubes then determines which of the two tests to use. The last step is convex body domination.

\subsection{Grouping partial sums of seminorms}
\begin{lem}\label{lem:groups}
Let $\rho_1,\ldots,\rho_n$ be seminorms on $\C^r$. Write $H_B=\sum_{i\in B}\rho_i$ for a block of consecutive indices and $H_k=\sum_{i=1}^k\rho_i$. There is a procedure recording blocks as the indices arrive, depending only on the prefix seen so far, such that
\begin{enumerate}
\item each index belongs to at most $r+1$ recorded blocks, counting repetitions,
\item for every $k$ and every $z\in\C^r$,
\begin{equation}\label{eq:groups}
 H_k(z)\le C_r\max_{B\ \mathrm{recorded\ by\ step}\ k} H_B(z).
\end{equation}
\end{enumerate}
\end{lem}
\begin{proof}
Set $\gamma=1/(2(r+1))$ and choose $0<\alpha<1$ so that
$(r+1)!\alpha\gamma^{-r}<1$. We keep a list of consecutive
blocks at each level $0,\ldots,r$. Read from the highest level
down, the current lists partition the prefix in its original order.
We retain a separate record of every block at its creation.

At step $k$, append $\{k\}$ to level zero and record it.
Whenever a list receives a block, write $U=\sum_{B\text{ in the list}}H_B$.
We merge the list if, in some direction $z$, it contributes a
substantial part of the prefix but no single block accounts for
a substantial part of the list. Precisely, we require
\begin{equation}\label{eq:merge}
 U(z)>0,\qquad U(z)\ge\gamma H_k(z),\qquad
 \max_{B\text{ in the list}}H_B(z)\le\alpha U(z).
\end{equation}
If such a $z$ exists, replace the entire list by its union,
append this block to the next level, clear the old level and
record the new block. Repeat at the receiving level.
Otherwise stop. An unchanged list cannot newly satisfy
\eqref{eq:merge}, since $H_k$ is pointwise nondecreasing in $k$.

Suppose a step passes beyond level $r$. The successive merges
at this same step produce nested blocks
$B_1\subseteq\cdots\subseteq B_{r+1}$. For each merge choose
a witness $z_i$ normalized by $H_{B_i}(z_i)=1$.
Since $B_{i-1}$ is one of the blocks merged to form $B_i$,
\[
 H_k(z_i)\le\gamma^{-1},\qquad
 H_{B_j}(z_i)\le H_{B_{i-1}}(z_i)\le\alpha
 \quad (j<i).
\]
By complex Hahn--Banach, extend $\lambda z_j\mapsto\lambda$
to a linear functional $\ell_j$ with $|\ell_j|\le H_{B_j}$.
Thus $M=(\ell_j(z_i))_{i,j=1}^{r+1}$ has diagonal entries one,
all entries bounded in modulus by $\gamma^{-1}$, and entries
below the diagonal bounded by $\alpha$. Every nonidentity
permutation $\sigma$ has $\sigma(i)<i$ for some $i$, whence
\[
 |\det M-1|
 \le\sum_{\sigma\ne{\rm id}}\prod_{i=1}^{r+1}|M_{i,\sigma(i)}|
 \le ((r+1)!-1)\alpha\gamma^{-r}<1.
\]
This contradicts $\operatorname{rank}M\le r$, since the rows
are images of the $z_i$ under a single linear map from $\C^r$.

Each index moves only to higher levels and thus occurs in at
most $r+1$ records. Finally, if $H_k(z)>0$, the partition
property gives a list with $U(z)\ge H_k(z)/(r+1)$.
The first two conditions in \eqref{eq:merge} hold for this $z$,
so the third must fail. Some recorded block therefore satisfies
$H_B(z)>\alpha H_k(z)/(r+1)$, proving \eqref{eq:groups}.
\end{proof}

\subsection{From chains to functions on cubes}
The argument applies to any factor
\begin{equation}\label{eq:factor}
 D(x,y)=a(x)^{\mathrm t}c(y),\qquad |D(x,y)|=|D(y,x)| ,
\end{equation}
where $a,c$ have $r$ complex entries in $L^{\max(p,p')}_{\loc}$. Use local spaces $\V_Q\subset L^{\max(p,p')}(Q)$ of dimension at most $r$ containing all entries of $\one_Q a$ and $\one_Q c$, with restrictions from larger cubes belonging to the smaller spaces. Extend their elements by zero and put $w_{Q,q}=0$ if $\V_Q=\{0\}$. For \eqref{eq:expand} take $a=(1,b_1,b_2,b_1b_2)^{\mathrm t}$ and $c=(b_1b_2,-b_2,-b_1,1)^{\mathrm t}$. The transpose in \eqref{eq:factor} has no conjugation.

Fix a finite family $\Sp$ in one dyadic grid. For $f\ge0$ and $Q\in\Sp$ put
\[
 F_Q(x)=\sum_{\substack{P\in\Sp\\P\supseteq Q}}\av P |D(x,y)|f(y)\ud y,\qquad x\in Q.
\]
This is the part of $\A_\Sp^D f$ accumulated from the largest cube down through $Q$.

\begin{lem}\label{lem:ancestors}
For $t\in\{p,p'\}$ and $0\le f\in L^t$, there is a finite list $(G_j,v_j)$ with $G_j\in\Sp$ and $v_j\in\V_{G_j}$ such that
\begin{equation}\label{eq:ancestors}
 F_Q(x)\lesssim_r\max_{j:G_j\supseteq Q}|v_j(x)|\quad(x\in Q),\qquad
 \sum_j\|v_j\|_t^t\lesssim_{r,t}\|\A_\Sp^D f\|_t^t .
\end{equation}
Cubes in the list may repeat.
\end{lem}
\begin{proof}
For each $P\in\Sp$ define the seminorm
\[
 \rho_P(z)=\av P |z^{\mathrm t}c(y)|f(y)\ud y,
 \qquad
 F_Q(x)=\sum_{P\supseteq Q,\,P\in\Sp}\rho_P(a(x))
 \quad(x\in Q).
\]
Thus $F_Q$ is a prefix sum along the chain from a maximal cube
down to $Q$. Start the procedure of Lemma~\ref{lem:groups}
at each maximal cube. Each child inherits a copy of its parent's
current lists before adding its own seminorm. Since the procedure
depends only on the prefix, a block $B$ shared by several branches
is recorded just once, at its creation cube $G_B$. By \eqref{eq:groups},
\[
 F_Q(x)\lesssim_r\max_{B:G_B\supseteq Q}H_B(a(x)),
 \qquad x\in Q.
\]

To represent each block by functions in $\V_{G_B}$, consider
the compact set of linear forms $\ell$ with $|\ell|\le H_B$.
By Hahn--Banach, $H_B(z)=\sup_\ell|\ell(z)|$. Applying the
determinant selection of \secref{sec:spaces} in the span of
these forms gives $m_B\le r$ forms satisfying
\[
 \max_{j\le m_B}|\ell_{B,j}(z)|\le H_B(z)
 \le r\max_{j\le m_B}|\ell_{B,j}(z)|.
\]
Hence $v_{B,j}=\one_{G_B}\ell_{B,j}(a)\in\V_{G_B}$ give the
first estimate in \eqref{eq:ancestors}.

For fixed $x$, only records along the chain containing $x$
contribute. By the multiplicity bound in Lemma~\ref{lem:groups},
\[
 \sum_{B,j}|v_{B,j}(x)|
 \le r\sum_{B:G_B\ni x}H_B(a(x))
 \le r(r+1)\sum_{P\in\Sp:\,P\ni x}\rho_P(a(x))
 =r(r+1)\A_\Sp^D f(x).
\]
Since $\sum_{B,j}|v_{B,j}|^t\le(\sum_{B,j}|v_{B,j}|)^t$,
integration proves the second estimate.
\end{proof}

\subsection{From the two dual tests to the commutator bound}
We first characterize the norm on a fixed dyadic family. The
constants will be independent of the family, so we can then
pass to arbitrary sparse families and apply convex body domination.
\begin{prop}\label{prop:dyad}
For the finite dyadic family above, let $B_q(\Sp,D)=\sup_Q\|\A_\Sp^D w_{Q,q}\|_q$. Then
\begin{equation}\label{eq:dyad}
 \|\A_\Sp^D\|_{p\to p}\simeq_{r,p} B_p(\Sp,D)+B_{p'}(\Sp,D).
\end{equation}
\end{prop}
\begin{proof}
The kernel of $\A_\Sp^D$ is nonnegative and symmetric. Duality and \eqref{eq:envelope} give the bound for the tests. For the converse put $L=\|\A_\Sp^D\|_{p\to p}$ and suppose $L>0$. The kernel belongs to $L^p_x(L^{p'}_y)$ by finiteness and \eqref{eq:factor}. Approximation by finite linear combinations of rectangle indicators in this norm gives operator norm approximation by finite rank operators. Thus $\A_\Sp^D$ is compact. By weak compactness of the unit ball and positivity there are nonnegative unit vectors $f\in L^p$, $g\in L^{p'}$ with $\int (\A_\Sp^D f)g=L$. Equality in H\"older in both directions yields
\begin{equation}\label{eq:extreme}
 \A_\Sp^D f=L g^{p'-1},\qquad \A_\Sp^D g=L f^{p-1}.
\end{equation}

\smallskip\noindent\emph{Retaining the large partial sums.}
Use $F_Q$ for $f$ and denote the corresponding sum for $g$ by $F_Q^g$. In the pairing
\[
 L=\sum_{Q\in\Sp}|Q|^{-1}\iint_{Q^2}|D(x,y)|f(y)g(x)\ud y\ud x
\]
retain only triples $(Q,x,y)$ with
$F_Q(x)\ge \A_\Sp^D f(x)/4$ and $F_Q^g(y)\ge \A_\Sp^D g(y)/4$.
For fixed $x$ the cubes failing the first inequality form an initial segment of its chain. Their entire contribution before multiplication by $g(x)$ is at most $\A_\Sp^D f(x)/4$. The other exclusion costs at most $L/4$ by symmetry. The remaining integral is therefore at least $L/2$.

\smallskip\noindent\emph{Replacing both inputs.}
Apply Lemma~\ref{lem:ancestors} to $f$ and $g$, obtaining lists $(G_j,v_j)$ and $(U_i,u_i)$, respectively. Set
\[
 h_i=(|u_i|/L)^{p'-1},\qquad k_j=(|v_j|/L)^{p-1}.
\]
By \eqref{eq:ancestors} and \eqref{eq:extreme},
\begin{equation}\label{eq:budget}\begin{gathered}
 \sum_i\|h_i\|_p^p+\sum_j\|k_j\|_{p'}^{p'}\lesssim_{r,p}1,\\
 \|\A_\Sp^D h_i\|_p\le B_p(\Sp,D)\|h_i\|_p,\quad
 \|\A_\Sp^D k_j\|_{p'}\le B_{p'}(\Sp,D)\|k_j\|_{p'} .
\end{gathered}\end{equation}
Indeed $h_i\le\|h_i\|_p w_{U_i,p}$ by \eqref{eq:envelope}, and likewise for $k_j$. On the retained triples \eqref{eq:extreme} gives
\begin{equation}\label{eq:maxpair}
 f(y)g(x)\lesssim_{r,p}
 \max_{i:U_i\supseteq Q}h_i(y)\,\max_{j:G_j\supseteq Q}k_j(x).
\end{equation}

\smallskip\noindent\emph{Summing without a depth factor.}
Choose maximizing indices in \eqref{eq:maxpair} wherever its right side is positive. Their cubes are comparable because both contain $Q$. Suppose first that $U_i\subseteq G_j$. For fixed $i$ the restrictions of all $v_l$ with $G_l\supseteq U_i$ belong to $\V_{U_i}$. The determinant selection gives a set $J(i)$ of at most $r$ such indices so that on $U_i$
\[
 \max_{l:G_l\supseteq U_i}|v_l|\le r\max_{l\in J(i)}|v_l|.
\]
In particular $x\in U_i$ and $k_j(x)\le r^{p-1}\max_{l\in J(i)}k_l(x)$.
For each $l$, set
\[
 H_l=\max_{i:\,l\in J(i)}h_i,
\]
with the convention that the maximum over an empty
set is zero. Since $\#J(i)\le r$, we have
\[
 \sum_l\|H_l\|_p^p
 \le \sum_l\sum_{i:\,l\in J(i)}\|h_i\|_p^p
 =\sum_i\#J(i)\|h_i\|_p^p
 \le r\sum_i\|h_i\|_p^p.
\]
Thus in this ordering $f(y)g(x)\lesssim_{r,p}\sum_l H_l(y)k_l(x)$. The majorant is independent of $Q$, so positivity lets us restore every cube and integrate over all of $Q^2$. The contribution is at most a constant times
\[
 \sum_l\int H_l\,\A_\Sp^D  k_l
 \le B_{p'}(\Sp,D)\left(\sum_l\|H_l\|_p^p\right)^{1/p}
               \left(\sum_l\|k_l\|_{p'}^{p'}\right)^{1/p'}
 \lesssim_{r,p} B_{p'}(\Sp,D).
\]
For $G_j\subsetneq U_i$ select at most $r$ restrictions of $u_i$ on each $G_j$ and interchange $(h,p)$ with $(k,p')$. This gives $C_{r,p}B_p(\Sp,D)$. Together these bounds control $L/2$.
\end{proof}

\smallskip\noindent\emph{Uniform estimates over sparse families.}
For any fixed $0<\eta\le1/2$ we claim that
\begin{equation}\label{eq:family}
 \sup_{\Sp\ \eta\text{-sparse}}\|\A_\Sp^D\|_{p\to p}
 \simeq_{d,r,p,\eta}\PP_{p,p}+\PP_{p',p'},
\end{equation}
using $D$ throughout the tests. One direction follows from \eqref{eq:envelope} and symmetry. For the other, enlarge each cube $P$ to a cube $R(P)$ of side at most $6\ell(P)$ in one of the $3^d$ adjacent dyadic grids by the one-third trick. For nonnegative inputs the original summand is bounded by $6^d$ times the enlarged one. In each grid, counting repetitions,
\[
 \sum_{P:R(P)\subseteq R}|R(P)|\le 6^d\eta^{-1}|R|.
\]
Indeed the original major subsets are disjoint in $R$. Process the enlarged cubes in increasing order of size, using more than $2\cdot6^d/\eta$ colors. For some color the previously assigned cubes of that color contained in the current cube have total volume less than half its volume. Assign that color. Removing proper subcubes of the same color gives disjoint major subsets, and copies of the same cube receive different colors. Apply Proposition~\ref{prop:dyad} to each color. This proves \eqref{eq:family} for finite families, and monotone convergence gives the same bound for countable families.

\smallskip\noindent\emph{The commutator bound.} For an $L^2$-bounded Dini Calder\'on--Zygmund operator $T$ let
$T_D f=\sum_{\nu=1}^r a_\nu T(c_\nu f)$ in the sense of forms. For $f,g\in L^\infty_c$, convex body domination \cite[Theorem~3.4]{NPTV} gives
\begin{equation}\label{eq:fd}
 |\pair{T_D f}g|\lesssim_{d,r,T}\sum_{\Sp}
 \int \A_\Sp^D(|f|)\,|g|,
\end{equation}
with a bounded number of $\eta$-sparse families, $\eta=3^{-d}/2$. To see why the factor $D$ survives, apply the theorem to the vector $cf$. Each convex average uses one scalar multiplier $\varphi$ with $|\varphi|\le1$ for all coordinates. Contracting at $x$ with $a(x)^{\mathrm t}$ gives
\[
 \left|\av P a(x)^{\mathrm t}c(y) f(y)\varphi(y)\ud y\right|
 \le\av P|D(x,y)||f(y)|\ud y .
\]
For complex inputs use the real and imaginary coordinates together, so the multiplier is still common. A complex operator can first be split into the complexifications of its real and imaginary parts on real inputs. Both satisfy the same type of kernel and $L^2$ bounds. This proves \eqref{eq:fd}. For $D=\del$, the choice of $a,c$ following \eqref{eq:factor}
gives
\[
 T_{\del}f=T(b_1b_2f)-b_1T(b_2f)-b_2T(b_1f)+b_1b_2Tf
 =\cT T f.
\]
Combining \eqref{eq:fd} with \eqref{eq:family}, we obtain
\begin{align*}
 |\pair{\cT T f}g|
 &\lesssim_{d,T}
 \sup_{\Sp\ \eta\text{-sparse}}\|\A_\Sp^\del\|_{p\to p}
 \|f\|_p\|g\|_{p'}\\
 &\lesssim_{d,p,T}
 (\PP_{p,p}+\PP_{p',p'})\|f\|_p\|g\|_{p'}.
\end{align*}
By density and duality this proves
\[
 \|\cT T\|_{p\to p}\lesssim_{d,p,T}\PP_{p,p}+\PP_{p',p'}.
\]
In particular, taking $T=R_j$ and maximizing over $j$ gives
$\cN_p\lesssim_{d,p}\PP_{p,p}+\PP_{p',p'}$, as asserted in
Theorem~\ref{thm:main}.

\section{Strict improvement of the Orlicz sufficient condition}\label{sec:spikes}
We first show that every admissible triple controls the full
positive test. We then construct a single pair passing that test
for which all admissible separate bumps fail.

\subsection{From Orlicz bounds to the full positive test}
A Young function $A$ is continuous, convex and strictly increasing on $[0,\infty)$ with $A(0)=0$ and $A(t)/t\to\infty$. Write $\bar A(t)=\sup_{s\ge0}(st-A(s))$ and
\[
 \Phi\in B_2\iff \int_1^\infty \Phi(t)t^{-3}\ud t<\infty,\qquad
 \|f\|_{A,Q}=\inf\{\lambda>0:\avg{A(|f|/\lambda)}Q\le1\}.
\]
With $v_i=b_i-b_{i,Q}$ the quantities in \eqref{eq:HLO} are
\[
 S_{A,B}=\sup_Q\|v_1\|_{A,Q}\|v_2\|_{B,Q},\qquad
 T_C=\sup_Q\|v_1v_2\|_{C,Q},
\]
with a product taken as zero if either factor vanishes.
\begin{prop}\label{prop:orlicz}
For each admissible triple, $\PP_2\lesssim_{d,A,B,C} S_{A,B}+T_C$.
\end{prop}
\begin{proof}
Fix $Q,\Sp$ and a nonnegative unit vector $g\in L^2$.
Put $h=w_Q+g$. By Lemma~\ref{lem:envelope},
we have $\|h\|_2\lesssim1$. Then
\[
 \pair{\A_{\Sp}^{\del}w_Q}{g}
 \le \sum_{P\in\Sp}\frac1{|P|}\iint_{P^2}|\del(x,y)|h(y)h(x)\ud y\ud x.
\]
Subtract the means on $P$ in \eqref{eq:expand}. Orlicz H\"older bounds the integral divided by $|P|^2$ by a constant times
\[
 T_C\|h\|_{\bar C,P}\avg hP+
 S_{A,B}\|h\|_{\bar A,P}\|h\|_{\bar B,P}.
\]
On the disjoint major subsets $D_P$ these norms are dominated by $M_\Phi h(x)=\sup_{P\ni x}\|h\|_{\Phi,P}$ or the Hardy--Littlewood maximal function $M$. Since $|P|\le2|D_P|$, Cauchy--Schwarz and the $L^2$ bound for $M_\Phi$ when $\Phi\in B_2$ \cite{Perez} give the claim.
\end{proof}

\subsection{Paired spikes and strict inclusion}

\begin{proof}[Proof of Theorem~\ref{thm:spikes}]
For $k\ge1$, set
\[
 r_k=16^k,\qquad
 \ell_k=\tfrac14\,2^{-2k/d},\qquad
 a_k=2^k/\sqrt{k},
\]
and let
\[
 U_k=r_ke_1+[0,\ell_k]^d,\qquad
 V_k=U_k+e_1,\qquad
 b_1=\sum_k a_k\one_{U_k},\qquad
 b_2=\sum_k a_k\one_{V_k}.
\]
The cubes are pairwise disjoint and locally finite.
Writing $v_k=\ell_k^d$, we have
$a_k^2v_k=4^{-d}/k$.

Since $b_1b_2=0$, the kernel factor $\del$ is
supported on the rectangles $U_k\times V_m$
and their transposes. Moreover,
$\operatorname{dist}(U_k,V_k)\ge3/4$, while
$\operatorname{dist}(U_k,V_m)\gtrsim
16^{\max(k,m)}$ for $k\ne m$. Hence
\[
 \iint_{\R^{2d}}
 \frac{|\del(x,y)|^2}{|x-y|^{2d}}
 \ud y\ud x
 \lesssim_d
 \sum_{k\ge1}\frac1{k^2}
 +\sum_{m\ge2}\frac{16^{-2dm}}{m}
 \sum_{k<m}\frac1k
 <\infty .
\]
The supports of the two symbols are separated,
so \eqref{eq:form} identifies each $\cT R_j$
with the corresponding Hilbert--Schmidt
integral operator.
By \eqref{eq:count}, the kernel of
$\A_{\Sp}^{\del}$ is likewise dominated by
$C_d|\del(x,y)|/|x-y|^d$, uniformly over
all finite $1/2$-sparse families.
Lemma~\ref{lem:envelope} therefore gives
$\PP_2<\infty$.

We next show that every admissible pair of
Orlicz bumps fails. Let
\[
 Q_k=r_ke_1+[0,2]^d,\qquad
 t_k=|Q_k|/v_k=2^{3d}4^k.
\]
Each centered symbol has modulus at least $a_k/2$
on its own spike. Since
\[
 \|\one_E\|_{A,Q}
 =\frac{1}{A^{-1}(|Q|/|E|)}
 \qquad (E\subset Q,\ |E|>0),
\]
we obtain
\[
 S_{A,B}\ge
 \frac{a_k^2}{4A^{-1}(t_k)B^{-1}(t_k)}
 \simeq_d
 \frac{t_k}{kA^{-1}(t_k)B^{-1}(t_k)}.
\]
On the other hand, if $\bar A\in B_2$,
Young's inequality and Tonelli's theorem give
\[
 \int_1^\infty
 \frac{A^{-1}(t)^2}{t^2}\ud t
 \le 4\int_1^\infty
 \frac{\ud t}{\bar A^{-1}(t)^2}
 <\infty,
\]
where we used
\[
 \int_1^\infty\frac{\bar A(s)}{s^3}\ud s
 =\frac12\int_0^\infty
 \frac{\ud t}{\max\{1,\bar A^{-1}(t)\}^2}.
\]
By monotonicity and the disjointness of
$[t_k,2t_k]$, it follows that
\[
 \sum_k\frac{A^{-1}(t_k)^2}{t_k}<\infty.
\]
The same holds for $B$. Consequently,
Cauchy--Schwarz yields
\[
 \sum_k
 \frac{A^{-1}(t_k)B^{-1}(t_k)}{t_k}
 <\infty,
\]
contradicting the preceding lower bound
if $S_{A,B}<\infty$.

Finally, fix $x\in Q\cap U_k$.
If $Q$ meets no $V_m$ with $m\ne k$,
then either $b_{2,Q}=0$ or $\ell(Q)\ge3/4$,
and hence
\[
 b_1(x)b_{2,Q}\lesssim_d a_k^2v_k\lesssim_d1.
\]
Otherwise $\ell(Q)\gtrsim16^k$, so
\[
 b_1(x)b_{2,Q}
 \lesssim_d a_k16^{-dk}\sum_m a_mv_m
 \lesssim_d1.
\]
By symmetry and averaging, the same bound holds
for $b_2(x)b_{1,Q}$ and $b_{1,Q}b_{2,Q}$.
Since $b_1b_2=0$, expanding the centered
product completes the proof.
\end{proof}

\section{Two Cantor examples for the positive tests}\label{sec:model}
We prove Theorem~\ref{thm:tree} in every dimension, working throughout at $p=2$. The construction follows the idea of placing masses in Cantor gaps used in two-weight Hilbert transform examples \cite{LSU,Lacey}. We use the same terminal symbol $b$ in two finite trees of depth $n$. A second symbol $a_\tau$ is placed in the gaps, with $\tau=0$ for centered gaps and $\tau=1/8$ for displaced gaps. The estimates we need are
\begin{equation}\label{eq:targets}
\begin{array}{lll}
 \text{Displaced}& E_2(a_{1/8},b)\lesssim_d1,&
 \|C_{(a_{1/8},b)}R_1\|_{2\to2}\gtrsim_d\sqrt n,\\[2pt]
 \text{Centered}& \cN(a_0,b)\lesssim_d1,&
 \PP_2(a_0,b)\gtrsim_d\sqrt n .
\end{array}
\end{equation}
Here $n$ is sufficiently large. The equivalence $\PP_{2-\eps}\simeq_{d,\eps} E_2$ from Proposition~\ref{prop:output} explains the first entry. We pass from these estimates to fixed symbols at the end of the section.

\subsection{A common tree and two choices of gap position}
Start with the unit cube $I_0=[0,1)^d$. Put $\rho=2^{-2n-6}$ and $L_k=\rho^k$. For a cube $I$ of generation $k<n$ with center $z_I$ and side length $L_k$, let
\begin{equation}\label{eq:placement}
 U_I=z_I+[-\rho L_k/2,\rho L_k/2)^d,\quad
 I^\pm=U_I\pm\tfrac38L_ke_1,\quad W_I=U_I-\tau L_ke_1.
\end{equation}
Only $I^-,I^+$ are subdivided further. Write $\J_k$ for the cubes at level $k$ and $\J^\circ=\bigcup_{k=0}^{n-1}\J_k$. The first-coordinate separation between any two of $W_I,I^-,I^+$ is at least $L_k/8$.

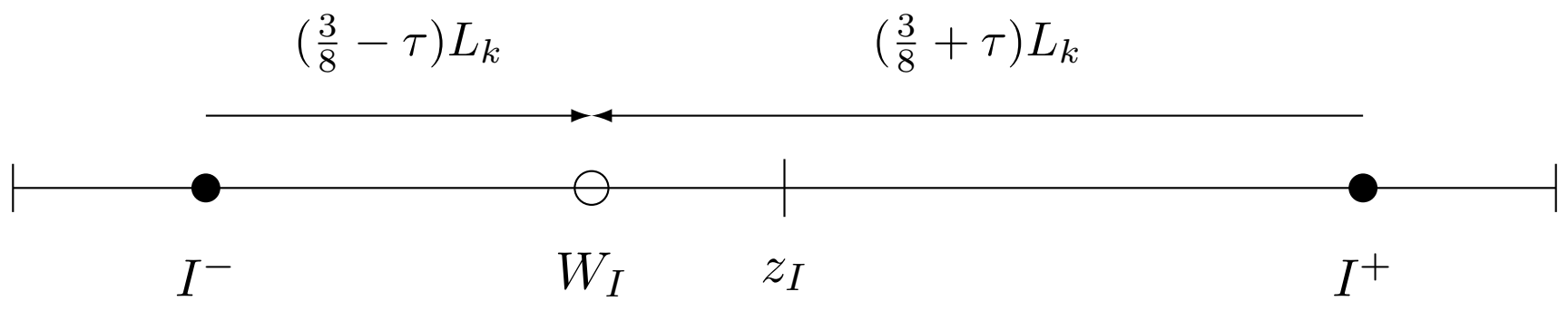
\begin{figure}[ht]
\centering
\setlength{\unitlength}{1pt}
\begin{picture}(348,83)
\put(14,39){\line(1,0){320}}
\put(14,34){\line(0,1){10}}\put(334,34){\line(0,1){10}}
\put(174,33){\line(0,1){12}}
\put(54,39){\circle*{6}}\put(294,39){\circle*{6}}
\put(134,39){\circle{7}}
\put(54,21){\makebox(0,0){$I^-$}}
\put(294,21){\makebox(0,0){$I^+$}}
\put(134,21){\makebox(0,0){$W_I$}}
\put(174,21){\makebox(0,0){$z_I$}}
\put(54,54){\vector(1,0){80}}\put(294,54){\vector(-1,0){160}}
\put(94,69){\makebox(0,0){\small$(\frac38-\tau)L_k$}}
\put(214,69){\makebox(0,0){\small$(\frac38+\tau)L_k$}}
\end{picture}
\caption{Centers in the first coordinate for $\tau=1/8$ in \eqref{eq:placement}. For $x\in W_I$ the first Riesz kernel is positive on $I^-$ and negative on $I^+$.}\label{fig:gap}
\end{figure}

Choose $b$ to be the sum of nonnegative smooth bumps supported inside the terminal cubes, each of squared $L^2$ norm $2^{-n}$. Write $a=a_\tau$ for a sum of nonnegative smooth bumps supported inside the gaps $W_I$, using a translate of the same bump for either position. With $d\sigma=b^2\,dx$ and $d\omega=a^2\,dx$, prescribe
\begin{equation}\label{eq:masses}
 \sigma(I)=2^{-k},\qquad \omega(W_I)=2^k L_k^{2d},
 \qquad L_k^{-d}\sqrt{\omega(W_I)\sigma(I)}=1
 \quad (I\in\J_k,\ k<n).
\end{equation}
Thus $\|b\|_2=1$ and $\|a\|_2^2=\sum_{k<n}4^k L_k^{2d}\lesssim1$. The last identity in \eqref{eq:masses} gives each node the same normalization.

\subsection{The exterior integral}
Disjointness gives $|\del(x,y)|^2\,dx\,dy=d\omega(x)d\sigma(y)+d\sigma(x)d\omega(y)$. Consider first $x\in W_I$ and $y\in\supp b\setminus I$. The two points belong to different children of a proper ancestor of $I$. Thus $|x-y|\ge L_k/(8\rho)$, and
\begin{equation}\label{eq:far}
 \sum_{k<n}\sum_{I\in\J_k}
 \int_{W_I}\int_{I^c}\frac{d\sigma(y)d\omega(x)}{|x-y|^{2d}}
 \lesssim_d \rho^{2d}\sum_{k<n}4^k\lesssim_d 2^{-2n}.
\end{equation}
This controls both orientations of the contribution from outside $I$, for every test cube $Q$.

It remains to consider $x\in W_I$ and $y\in I\cap\supp b$. Now $L_k/8\le |x-y|_\infty\le L_k$. For one point to lie in $Q$ and the other outside $3Q$ we must have $L_k\ge\ell(Q)$. Let $K$ be the largest $k<n$ with this property, omitting the sum if there is none. If the terminal point is in $Q$, the squared integral is at most
\[
 C_d\sum_{k=0}^K L_k^{-2d}\sum_{I\in\J_k}\omega(W_I)\sigma(I\cap Q)
 = C_d\,\sigma(Q)\sum_{k=0}^K 2^k\lesssim_d1 .
\]
Indeed $Q$ meets at most one generation $K$ cube, so $\sigma(Q)\le2^{-K}$. If the gap point is in $Q$, at most one gap of generations $0,\ldots,K$ can meet $Q$. To see both separation claims, any two distinct members of the collection of level $K$ cubes and gaps of levels strictly below $K$ are separated by at least $L_{K-1}/8>L_K$ when $K\ge1$. There is only one level $K$ gap in each level $K$ cube. The case $K=0$ is immediate. The possible single gap contributes at most $C_d L_k^{-2d}\omega(W_I)\sigma(I)=C_d$. This proves $E_2(a_\tau,b)\lesssim_d1$ for both choices of $\tau$.

\subsection{The effect of moving the gap}
The two off-diagonal blocks of the commutator are $-aR_j(b\cdot)$ and its negative adjoint. They act between the two disjoint supports, so the norm equals that of either block. Set $T_j=c_d^{-1}aR_j(b\cdot)$ and define
\[
 u_I=\frac{a\one_{W_I}}{\sqrt{\omega(W_I)}},\qquad
 h_I=\frac{b(\one_{I^-}-\one_{I^+})}{\sqrt{\sigma(I)}},\qquad
 g_I=\frac{b\one_I}{\sqrt{\sigma(I)}} .
\]
The $u_I$ are orthonormal by disjointness. The $h_I$ are orthonormal because the children have equal $\sigma$-mass and an ancestor difference is a constant multiple of $b$ on each descendant.

Put $\kappa_\pm=(3/8\pm\tau)^{-d}$, $\alpha=(\kappa_-+\kappa_+)/2$ and $\beta=(\kappa_--\kappa_+)/2$. We claim that
\begin{equation}\label{eq:model}
 T_1f=\sum_{I\in\J^\circ}u_I\big(\alpha\pair f{h_I}+\beta\pair f{g_I}\big)+D_1f,
 \qquad T_j=D_j\quad(j>1),
\end{equation}
with $\|D_j\|_{\HS}\lesssim_d2^{-n}$. In fact, for $x\in W_I$ and $y$ in the left or right child, the first component of $(x-y)/|x-y|^{d+1}$ has respective leading coefficients $\kappa_- L_k^{-d}$ and $-\kappa_+ L_k^{-d}$. The mean value theorem bounds the errors and all transverse components by $C_d\rho L_k^{-d}$. The identity
\[
 (\kappa_-,-\kappa_+)=\alpha(1,-1)+\beta(1,1)
\]
and \eqref{eq:masses} give the main term. The squared error on these rectangles is bounded by
\[
 C_d\rho^2\sum_{k<n}\sum_{I\in\J_k}L_k^{-2d}\omega(W_I)\sigma(I)
 =C_d\rho^2\sum_{k<n}2^k\lesssim_d2^{-2n}.
\]
The remaining squared error is bounded by \eqref{eq:far}, proving \eqref{eq:model}.

For $\tau=0$ we have $\beta=0$. Bessel's inequality for the $h_I$ and orthogonality of the $u_I$ give $\cN(a_0,b)\lesssim_d1$. For $\tau=1/8$ we have $\beta\ne0$. Take the unit input $f=b$. Then $\pair b{h_I}=0$ and $\pair b{g_I}=\sqrt{\sigma(I)}$. Consequently
\[
 \|T_1 b\|_2\ge |\beta|\left(\sum_{I\in\J^\circ}\sigma(I)\right)^{1/2}
                  - C_d2^{-n}
 =|\beta|\sqrt n-C_d2^{-n}.
\]
This proves the displaced lower bound using one fixed input on each tree.

\subsection{The positive test on the centered tree}
Use $Q=I_0$ and $\Sp=\J^\circ$. Removing both children from each internal cube gives disjoint major subsets of relative measure $1-2\rho^d\ge1/2$. Since $b$ is a unit vector in $\V_{I_0}$, we have $w_{I_0}\ge b$. On $W_I$ retain just the summand for $I$ to obtain
\[
 \A_\Sp^\del w_{I_0}(x)\ge a_0(x)L_k^{-d}\int_I b^2
 =a_0(x)L_k^{-d}\sigma(I).
\]
The gaps are disjoint. Hence
\[
 \|\A_\Sp^\del w_{I_0}\|_2^2
 \ge\sum_{k<n}\sum_{I\in\J_k}L_k^{-2d}\omega(W_I)\sigma(I)^2
 =\sum_{k<n}\sum_{I\in\J_k}\sigma(I)=n .
\]
This proves the remaining estimate in \eqref{eq:targets}. The two child contributions add at every generation even when their signed average cancels.

\subsection{From finite trees to fixed symbols}
\begin{proof}[Proof of Theorem~\ref{thm:tree}]
For $l\ge1$ take a tree of depth $n_l=l^6$ with terminal symbol $b_l$ and gap symbols $a_{\tau,l}$. Translate the roots by $t_l=4le_1$ and set
\[
 A_\tau(x)=\sum_{l\ge1}l^{-1}a_{\tau,l}(x-t_l),\qquad
 B(x)=\sum_{l\ge1}l^{-1}b_l(x-t_l).
\]
The sums are locally finite. The uniform $L^2$ bounds and disjoint roots give smooth, square-integrable symbols with $A_\tau B=0$. On pairs of distinct roots, $|\del(x,y)|/|x-y|^d$ is square integrable since the roots are uniformly separated and both symbols belong to $L^2$. These pairs give a bounded contribution to $E_2$ and a Hilbert--Schmidt term in every commutator.

On pairs from the same root, the kernel in block $l$ acquires the scalar $l^{-2}$. For the displaced pair the squared exterior integrals thus sum to at most $C_d\sum_l l^{-4}$ uniformly in the test cube. Proposition~\ref{prop:output} gives $\PP_{2-\eps}(A_{1/8},B)<\infty$ for every $0<\eps\le1$. Restricting both input and output to the $l$th root gives an $R_1$ commutator norm at least $c_d l^{-2}\sqrt{n_l}=c_dl$ for large $l$. This proves \eqref{eq:lowfailure}.

For the centered pair the diagonal blocks form a direct sum with norms bounded by $C_d l^{-2}$. Thus every commutator is bounded. On each root the local span is unchanged by multiplying both symbols by $l^{-1}$. Testing on this root and its internal cubes gives $\PP_2(A_0,B)\ge l^{-2}\sqrt{n_l}=l$. This proves \eqref{eq:highfailure}.
\end{proof}

\begin{rem}
The two constructions exhibit different limitations of
the positive tests. The exterior condition does not
detect the accumulation of local averages across
generations, whereas the full positive test does not
capture the cancellation between the two children
of a Cantor cube. Both effects occur within the same
geometric construction.
\end{rem}

\section{Mixed commutators of arbitrary order}\label{sec:higher}
We return to $1<p<\infty$. Two features of the kernel factor enter the estimates in Sections~\ref{sec:necessary} and~\ref{sec:positive}. Its input and output slices belong locally to a common finite-dimensional space, and its modulus is symmetric. Both properties persist at every order.

Let $\bb=(b_1,\ldots,b_m)$, $m\ge1$, and $[m]=\{1,\ldots,m\}$. For $I\subseteq[m]$ set $b_I=\prod_{i\in I}b_i$ with $b_\varnothing=1$. Assume $b_I\in L^{\max(p,p')}_{\loc}$ for every $I$. Write
\[
 C_{\bb}T=[b_1,[b_2,\ldots,[b_m,T]\ldots]],\qquad
 \cN_p^{(m)}=\max_{1\le j\le d}\|C_{\bb}R_j\|_{p\to p}.
\]
For $f,g\in L^\infty_c$ use the form
$\sum_{I\subseteq[m]}(-1)^{m-|I|}\pair{T(b_{I^c}f)}{\overline{b_I}g}$.
Define all tests as in \secref{sec:intro} with the local space and kernel factor
\begin{equation*}
 \begin{aligned}
 \V_Q^{(m)}&=\one_Q\lspan_{\C}\{b_I:I\subseteq[m]\},\\
 \del_{\bb}(x,y)&=\prod_{i=1}^m(b_i(x)-b_i(y))
 =\sum_{I\subseteq[m]}(-1)^{m-|I|}b_I(x)b_{I^c}(y).
 \end{aligned}
\end{equation*}

\begin{cor}[Higher-order estimates]\label{cor:higher}
For $q\in\{p,p'\}$ and $1\le s<q$,
\[
 \PP_{q,s}\simeq E_q\lesssim\Tt_q\lesssim\cN_p^{(m)}
 \lesssim\PP_{p,p}+\PP_{p',p'}.
\]
The constants depend only on $d,m,p,s$ and the fixed cutoff. The upper estimate holds also for $L^2$-bounded Dini Calder\'on--Zygmund operators, with additional dependence on the operator.
\end{cor}
\begin{proof}
The expansion above puts every input slice $\one_Q\del_{\bb}(x,\cdot)$ in $\V_Q^{(m)}$, of dimension at most $2^m$. The modulation identity \eqref{eq:mod} applies term by term. Moreover $\del_{\bb}(y,x)=(-1)^m\del_{\bb}(x,y)$, so transposition of the Riesz commutator contributes the sign $(-1)^{m+1}$. Hence $\cN_p^{(m)}=\cN_{p'}^{(m)}$. The net argument of Lemma~\ref{lem:exterior} and the proof of Proposition~\ref{prop:output} now give the first three comparisons.

For sufficiency take $a_I=b_I$ and $c_I=(-1)^{m-|I|}b_{I^c}$ in \eqref{eq:factor}. The modulus of $\del_{\bb}$ is symmetric even for odd $m$. Thus \eqref{eq:family} and \eqref{eq:fd} apply with $r=2^m$ and yield the last estimate.
\end{proof}

\begin{rem}[Coincident symbols]
If $b_1=\cdots=b_m=b$, the local space reduces to the span of
$\one_Q b^j$, $0\le j\le m$. In this case
\[
 \|b\|_{\BMO}^m\lesssim E_p\lesssim\cN_p^{(m)}
 \lesssim\PP_{p,p}+\PP_{p',p'}\lesssim\|b\|_{\BMO}^m .
\]
Indeed, Jensen's inequality and Lemma~\ref{lem:moment} give the
first bound by averaging $|b(x)-b(y)|^m$ over $Q^2$.
For the last bound choose $u>\max(p,p')$. John--Nirenberg
\cite{JN} gives $M_u(\del_{\bb})\lesssim_{d,m,u}\|b\|_{\BMO}^m$.
H\"older's inequality on each $P^2$ and sparseness then bound the
positive form by
$2M_u(\del_{\bb})\int \cM_{u'}f\,\cM_{u'}g$ for $f,g\ge0$.
Since $u'<\min(p,p')$, the claim follows from the maximal theorem
and Lemma~\ref{lem:envelope}.
\end{rem}

\section*{Acknowledgments}
The author would like to express his sincere gratitude
to his advisor, Professor Kangwei Li, for suggesting
the problem studied in this paper and for his invaluable
guidance, insightful discussions, and continuous
encouragement throughout the preparation of this work.

\bibliographystyle{amsplain}
\bibliography{JointReferences}

\end{document}